\documentclass[11pt,reqno]{amsart}
\usepackage[letterpaper,hmargin=.9in,top=.9in,bottom=.85in,headheight=14pt,headsep=19pt]{geometry}
\usepackage{amsmath,amssymb,mathtools,mathrsfs,microtype,xcolor,fancyhdr}
\definecolor{ink}{HTML}{183B55}
\definecolor{accent}{HTML}{156254}
\usepackage[colorlinks,linkcolor=accent,citecolor=accent,urlcolor=ink,
 pdftitle={A real-variable proof of the weak-type Carleson theorem}]{hyperref}
\fancypagestyle{note}{\fancyhf{}
 \fancyhead[L]{\small\scshape The weak-type Carleson theorem}
 \fancyhead[R]{\small Fragkos--Krause}
 \fancyfoot[C]{\thepage}}
\newtheorem{theorem}{Theorem}
\newtheorem{lemma}{Lemma}
\newtheorem{proposition}{Proposition}
\newcommand{\R}{\mathbb R}
\newcommand{\Z}{\mathbb Z}
\newcommand{\one}{\mathbf 1}
\newcommand{\HL}{M_{\mathrm{HL}}}
\newcommand{\av}[2]{\langle #1\rangle_{#2}}
\newcommand{\Cj}{\mathbf C_j}
\newcommand{\GG}{\mathcal G}
\newcommand{\PP}{\mathcal P}
\newcommand{\RR}{\mathscr R}
\newcommand{\Car}{\mathcal C}
\newcommand{\BMO}{\mathrm{BMO}}
\newcommand{\headpar}[1]{\par\addvspace{5pt}\noindent{\bfseries #1}\enspace}
\newcommand{\parttitle}[1]{\section*{#1}}
\begin{document}
\title{A real-variable proof of the weak-type Carleson theorem}

\author{Anastasios Fragkos}
\address{
Department of Mathematics,
Georgia Tech \\
686 Cherry Street, Atlanta, GA 30332-0160 USA}
\email{anastasiosfragkos@gatech.edu}

\author{Ben Krause}
\address{
Department of Mathematics,
University of Bristol \\
Beacon House, Queens Rd, Bristol BS8 1QU}
\email{ben.krause@bristol.ac.uk}

\date{}
\thanks{The role of ChatGPT in developing the stopping time used here is
described in \cite[$\S$1.4]{FK}. We also acknowledge its assistance in
preparing and checking earlier drafts of this note.}

\begin{abstract}
For $1<p<\infty$ we give a real-variable proof that the Carleson operator
maps $L^p(\R)$ to $L^{p,\infty}(\R)$ with norm $O(p+p')$.
\end{abstract}

\vspace*{0pt}
\maketitle
\vspace{-7pt}
\pagestyle{note}
\setlength{\abovedisplayskip}{4pt plus 1pt minus 2pt}
\setlength{\belowdisplayskip}{4pt plus 1pt minus 2pt}
\setlength{\abovedisplayshortskip}{3pt plus 1pt}
\setlength{\belowdisplayshortskip}{5pt plus 1pt minus 1pt}

Let $H$ denote the Hilbert transform with kernel $1/t$. Set
$e(t)=e^{2\pi\mathrm i t}$, $f_\xi(t)=e(-\xi t)f(t)$ and
\[
 \Car f(x)=\sup_{\xi\in\R}|Hf_\xi(x)|.
\]
\begin{theorem}\label{t:main}
For $1<p<\infty$ and $f\in L^p(\R)$ we have
\[
 \|\Car f\|_{p,\infty}\lesssim (p+p')\|f\|_p
\]
with an absolute implied constant.
\end{theorem}

For $p=2$, this result goes back to Carleson \cite{C}, with the full range of exponents due to Hunt \cite{Hunt} (without the quantitative dependence); Theorem \ref{t:main} is the key ingredient in proving almost everywhere convergence of Fourier series. More recent proofs of Carleson's theorem are due to Fefferman \cite{Fef} and Lacey-Thiele \cite{LTh}; the current state of the art is due to one of us, joint with di Plinio \cite{DF}.

The proof we provide differs from all existing work on the literature, in that we largely foregoe modulation-invariant arguments, appealing instead to Calder\'{o}n-Zygmund methods (BMO theory), combined with some additive combinatorial input. Our approach derives from recent work on the (Discrete) Polynomial Carleson Operator \cite{FK}, but the current setting admits a particularly short argument; we refer the reader to \cite{FK} for an in-depth discussion of our approach, but the basic conceit is to view $\mathcal{C}$ is a Hilbert transform applied to a family of modulates, as opposed to a modulation-invariant operator, and to appeal to more directly to pointwise arguments, up to exceptional set considerations.

\headpar{Reduction.}
For $0<|I|<\infty$ write $\av{g}{I}=|I|^{-1}\int_I g$
and let $cI$ denote the concentric interval of length $c|I|$.
Put $q=\min(p,2)$, so $q'=\max(p',2)$, and set
\[
 \HL g(x)=\sup_{I\ni x}\av{|g|}{I},\qquad
 M_rg=(\HL(|g|^r))^{1/r},\qquad \GG(g)=\{M_qg\le1\}.
\]
For $\delta_i=2^{-i}$, $i\ge1$, and $O_\delta=\{\HL f>\delta\}$ we will prove
\begin{equation}\label{dist}
 |\GG(f)\cap\{\Car f>C(p+p')\}|
 \lesssim\sum_{i\ge1}\delta_i^{p+1}|O_{\delta_i}|.
\end{equation}

\headpar{The correlation test.}
Fix an even $\chi\in C_c^\infty((-1,1))$ equal to one on $[-1/2,1/2]$ and nonincreasing on $[0,\infty)$.
For $j\in\Z$ put $R_j=2^j$ and, for integers $a\le b$, set
\[
 k_j(t)=\frac{\chi(t/R_j)-\chi(2t/R_j)}{t},\qquad
 T_jg=k_j*g,\qquad S_{a,b}g=\sum_{j=a}^bT_jg;
\]
it suffices to prove \eqref{dist} for $\sup_{a\le b,\,\xi\in\R}|S_{a,b}f_\xi|$.

Put $C_r(x)=[x-r,x+r]$ and $W_j(x)=C_{8R_j}(x)$. Since $k_j$ is
supported in $C_{R_j}(0)$ and $\|k_j'\|_\infty\lesssim R_j^{-2}$,
integration by parts against a primitive of $g$ based at the left
endpoint of $W_j(x)$ yields, with $V$ ranging over intervals,
\begin{equation}\label{single}
 |T_jg(x)|\lesssim\Cj g(x):=\frac1{|W_j(x)|}
 \sup_{V\subseteq W_j(x)}\left|\int_V g\right|\le\HL g(x).
\end{equation}
In the next section, we extend \eqref{single} to a multi-scale setting, away from an exponentially small exceptional set.
\parttitle{Bounded replacement}
\begin{proposition}\label{fixed}
Let $g\in L^p(\R)$, let $K$ be an interval of dyadic length, and fix
$0<\delta<1$ and $u\ge1$. There are absolute constants $c,C>0$ and a set
$\mathcal E\subseteq3K\cap\GG(g)$ with
\begin{equation}\label{exceptions}
 |\mathcal E|\le C\delta^{-1/2}e^{-cu}|K|
\end{equation}
so that for every $x\in(3K\cap\GG(g))\setminus\mathcal E$ and
every finite interval of indices $[a,b]$,
\begin{equation}\label{block}
 16R_b\le |K|,\qquad
 \max_{a\le j\le b}\Cj g(x)\le3\delta
 \quad\Longrightarrow\quad |S_{a,b}g(x)|\le Cu\sqrt\delta .
\end{equation}
\end{proposition}

We may assume $3K$ meets $\GG(g)$. Call $[a,b]$ \emph{admissible}
at $x\in3K\cap\GG(g)$ if it satisfies the hypotheses in \eqref{block}, and set $\gamma=\sqrt\delta$, $\tau=\gamma/4$, $A=6$ and $H_0=384$.

\headpar{Dyadic grids.}
In each of the grids
\[
 \mathcal D^\nu=\{2^k([0,1)+m+(-1)^k\nu/3):k,m\in\Z\},
 \qquad \nu=0,1,
\]
take as roots the intervals $T$ of length $|K|$ meeting $3K$.
Within each grid they are disjoint and lie in $5K$, so
$\sum_T(|T|+\int_T|g|)\lesssim |K|$ since $5K$ meets $\GG(g)$.

Given an admissible $[a,b]$ at $x$, the two sets of endpoints at length
$8R_b$ are separated by $8R_b/3>2R_b$. Thus one grid supplies an interval $I$ with
\begin{equation}\label{ins}
 C_{R_b}(x)\subseteq I\subseteq W_b(x),\qquad |I|=8R_b,\qquad
 |\av{g}{I}|\le 3\delta\frac{|W_b(x)|}{|I|}=A\delta.
\end{equation}
At smaller scales the kernel sees only part of $I$, so cancellation
of $g-\av{g}{I}$ on $I$ alone is of little use; we will average on
subintervals that are small compared with every scale at which they contribute.

\headpar{Light intervals and supportive parents.}
Call a dyadic interval $Q$ \emph{light} if $|\av{g}{Q}|\le A\gamma$
and \emph{heavy} if $|\av{g}{Q}|>H_0\gamma$, so that in particular $I$ in
\eqref{ins} is light. Call $B$ a \emph{supportive parent} if it has
a heavy child, and fix one such child $B'$.

Let $\mathcal L(S)$ be the maximal light dyadic subintervals of $S$
and $\PP_R$ the maximal supportive parents contained in a light
interval $R$, allowing equality in both definitions.
Start with $\mathcal L(T)$ in each root $T$; for each selected $R$,
restart in \emph{both} children of every $B\in\PP_R$, $\operatorname{ch}(B)$, and set
\begin{equation}\label{recursion}
 \RR_0(T)=\mathcal L(T),\qquad
 \RR_{m+1}(T)=\bigcup_{R\in\RR_m(T)}\ \bigcup_{B\in\PP_R}
 \ \bigcup_{S\in\operatorname{ch}(B)}\mathcal L(S).
\end{equation}
Finally, consolidate $\RR(T)=\bigcup_{m\ge0}\RR_m(T)$ and $\RR=\bigcup_T\RR(T)$.

\begin{lemma}[Packing of light intervals]\label{lightpack}
The selected intervals satisfy
\begin{equation}\label{packR}
 \sum_{\nu=0}^1
 \sum_{\substack{T\in\mathcal D^\nu\\
      |T|=|K|,\ T\cap3K\ne\varnothing}}
 \sum_{R\in\RR(T)}|R|\lesssim\gamma^{-1}|K|.
\end{equation}
\end{lemma}
\begin{proof}
Fix $T$ and put $\Omega_m=\bigcup_{R\in\RR_m(T)}R$ so that the $\Omega_m$ are nested and each generation is pairwise disjoint.
For $R\in\RR_m(T)$ and $B\in\PP_R$ set
\[ E_B=B'\setminus\bigcup_{Q\in\mathcal L(B')}Q \]
so that, by \eqref{recursion}, $E_B\subseteq\Omega_m\setminus\Omega_{m+1}$ and in particular the $E_B$ are disjoint across all generations in $T$. Since $B'$ is heavy and the $Q$ are light,
\[
 \int_{E_B}|g|\ge
 \left|\int_{B'}g\right|-\sum_{Q\in\mathcal L(B')}\left|\int_Qg\right|
 >(H_0-A)\gamma|B'|=\tfrac12(H_0-A)\gamma|B|,
\]
and since the intervals in $\RR_0(T)$ have total length at most $|T|$,
\[
 \sum_{R\in\RR(T)}|R|
 \le |T|+\sum_{R\in\RR(T)}\sum_{B\in\PP_R}|B|
 \le |T|+\frac{2}{(H_0-A)\gamma}\int_T|g|;
\]
summing over $T$ proves \eqref{packR}.
\end{proof}

\headpar{The bounded part.}
For each $R\in\RR$ replace $g$ on each $B\in\PP_R$ by its mean, setting
\[
 h_B=(g-\av{g}{B})\one_B,\qquad
 g_R=g\one_R-\sum_{B\in\PP_R}h_B.
\]
By maximality and dyadic differentiation, $\|g_R\|_\infty\le H_0\gamma$.
For $\mathcal S v=\sup_{a\le b}|S_{a,b}v|$, the standard $L^2$ and
$\BMO$ estimates yield
$\av{\mathcal S g_R}{R}+\|\mathcal S g_R\|_{\BMO}\lesssim\gamma$,
so by John--Nirenberg there exist absolute constants $0 < c,C < \infty$ so that
\begin{equation}\label{tail}
 |\{x\in R:\mathcal S g_R(x)>Cu\gamma\}|\lesssim e^{-cu}|R|.
\end{equation}

\begin{lemma}[Master light interval]\label{master}
For each admissible $[a,b]$ at $x$ there is an $R\in\RR$ containing
$C_{R_b}(x)$ such that, for every $a\le j\le b$,
\begin{equation}\label{short}
 B\in\PP_R,\qquad B\cap C_{R_j}(x)\ne\varnothing
 \quad\Longrightarrow\quad |B|\le\tau R_j.
\end{equation}
\end{lemma}
\begin{proof}
In the grid containing $I$ from \eqref{ins}, its ancestor $T$ of length
$|K|$ is a root since $|I|\le|K|/2$ and $x\in I\cap3K$.
As $I$ is light, a member of $\mathcal L(T)$ contains it;
declare the smallest $R\in\RR(T)$ containing $I$ to be its \emph{master interval}.

Every $B\in\PP_R$ meeting $I$ lies in $I$. Otherwise, there's some $S \in \text{ch}(B)$ containing $I$, and in particular some selected  $R'\in\mathcal L(S)$ with
$I\subseteq R'\subseteq S\subsetneq B\subseteq R$, contradicting minimality.

Now let $B\in\PP_R$ meet $C_{R_j}(x)$, so that $B\subseteq I\subseteq W_b(x)$, and take the least $i\in[j,b]$ with $B\subseteq W_i(x)$. Testing
$\mathbf C_i g(x)$ on the heavy child $B' \subset B$ yields the inequalities
\[
 H_0\gamma\frac{|B|}{2}<\left|\int_{B'}g\right|
 \le3\delta|W_i(x)|=48\delta R_i,
 \qquad |B|\le\frac{96}{H_0}\frac{\delta}{\gamma}R_i=\tau R_i.
\]
If $i>j$, then $R_j+|B|\le(1+2\tau)R_{i-1}\le8R_{i-1}$, so
$B\subseteq C_{R_j+|B|}(x)\subseteq W_{i-1}(x)$, a contradiction.
Thus $i=j$, as required.
\end{proof}

To control the error from all admissible blocks with master interval
$R$, put $m_B=\int_B|g|$ and define
\[
 D_R(z)=\sum_{B\in\PP_R}\ \sum_{j\in\Z:\,|B|\le\tau R_j}
 \frac{|B|\,m_B}{R_j^2}\,\one_{B+[-R_j,R_j]}(z).
\]

\begin{lemma}[Comparison]\label{compare}
For an admissible $[a,b]$ at $x$ with master interval $R$ we have
\[
 |S_{a,b}g(x)|\le\mathcal S g_R(x)+C D_R(x).
\]
\end{lemma}
\begin{proof}
Since $\operatorname{supp} k_j(x-\cdot)\subseteq C_{R_b}(x)\subseteq R$
for $a\le j\le b$, we have $S_{a,b}g(x)=S_{a,b}(g\one_R)(x)$.
Following the standard Calder\'{o}n-Zygmund approach, for $y_B\in B$, use $\int h_B=0$ to obtain the pointwise bound
\[
 |T_jh_B(x)|=
 \left|\int_B\big(k_j(x-y)-k_j(x-y_B)\big)h_B(y)\,dy\right|
 \lesssim\frac{|B|}{R_j^2}\,m_B ,
\]
since $\int_B|h_B|\le2m_B$ and $\|k_j'\|_\infty\lesssim R_j^{-2}$.
By Lemma~\ref{master} every contributing $B$ satisfies $|B|\le\tau R_j$, so summing over $B$ and $j$ proves the claim.
\end{proof}

\begin{proof}[Proof of Proposition~\ref{fixed}]
For $R\in\RR$ and $E\subseteq R\cap\GG(g)$ of positive measure we claim
\begin{equation}\label{dual}
 \int_E D_R\lesssim\tau\int_R |g|\HL\one_E
 \lesssim\tau|E|\Big(1+\log\frac{|R|}{|E|}\Big).
\end{equation}
Indeed, for $|B|\le\tau R_j$,
\[ |E\cap(B+[-R_j,R_j])|\le \inf_{y \in B} 3R_j\HL\one_E(y),\] so integrating against
$|g(y)|$ on $B$, and summing over (small) disjoint $B$ yields the first inequality.

For the second inequality, $E\subseteq R\cap\GG(g)$ implies
$\HL(|g|\one_R)\le1$ on $E$ and $\int_R|g|\le |R|$. The Fefferman--Stein
weighted weak $(1,1)$ inequality yields, for $0<v<1$,
\[
 \int_{R\cap\{\HL\one_E>v\}}|g|
 \lesssim v^{-1}\int_E\HL(|g|\one_R)\le v^{-1}|E|,
\]
so integrating $\min\{|R|,|E|/v\}$ over $0<v<1$ proves \eqref{dual}.

For each $R\in\RR$ take $E_R=\{z\in R\cap\GG(g):D_R(z)>u\tau\}$.
If $|E_R|>0$, \eqref{dual} implies $u\lesssim1+\log(|R|/|E_R|)$,
so $|E_R|\lesssim e^{-cu}|R|$. Remove from $3K\cap\GG(g)$ all the
$E_R$ and all the sets in \eqref{tail}. By \eqref{packR} the resulting
exceptional set $\mathcal E$ satisfies
\[
 |\mathcal E|\lesssim e^{-cu}\sum_{R\in\RR}|R|
 \lesssim \delta^{-1/2}e^{-cu}|K|;
\]
for each remaining $x$ and each admissible block, apply Lemma~\ref{compare} with its master interval to obtain
$|S_{a,b}g(x)|\lesssim u(\gamma+\tau)\lesssim u\sqrt\delta$.
\end{proof}

\parttitle{Representative frequencies}
We now select the pairs $(K,\omega)$ for which we will apply
Proposition~\ref{fixed} to $f_\omega$.

Fix $0<\delta<1$ and consider all pairs $(W_j(x),\xi)$ with
$x\in\GG(f)$, $\xi\in\R$ and $\Cj f_\xi(x)>\delta$.
Each $W_j(x)$ lies in $O_\delta$ since its average of $|f|$ exceeds
$\delta$, so in particular all dyadic lengths considered are bounded above.
Set $N_\delta=(2/\delta)^{q'}$ and $\rho=(12N_\delta)^{-1}$.

\begin{lemma}\label{packing}
One can select a finite or countable family of these pairs, called tops, with
\begin{equation}\label{sumtops}
 \sum_{(K,\omega)} |K|\le 2 N_\delta |O_\delta|,
\end{equation}
so that each pair $(W,\xi)$ is assigned to a top $(K,\omega)$ satisfying
\begin{equation}\label{tree}
 |W|\le |K|,\qquad W\subset 3K,\qquad
 |\xi-\omega||W|\le\rho^{-1}.
\end{equation}
\end{lemma}
\begin{proof}
Choose a remaining pair $(K,\omega)$ of greatest length, assign to it
all remaining pairs satisfying \eqref{tree}, remove them and repeat.
For a finite initial collection $\mathcal A$ of tops put
\[
 \mathcal A_I=\{(K,\omega)\in\mathcal A:K\subseteq I\},\qquad
 \Sigma_I=\sum_{(K,\omega)\in\mathcal A_I}|K|,\qquad
 \Lambda=\sup_I\Sigma_I/|I|,
\]
and for each $\alpha=(K,\omega)\in\mathcal A$ choose an interval
$V_\alpha\subseteq K$ such that
$\phi_\alpha(y)=e(\omega y)\one_{V_\alpha}(y)$ satisfies
$|\langle f,\phi_\alpha\rangle|>\delta|K|$.
Put $\lambda=(2/\delta)^{1/(q-1)}$ and $w=f\one_{\{|f|\le\lambda\}}$.
Since $K$ meets $\GG(f)$,
\[
 \int_K|f-w|\le \lambda^{1-q}\int_K|f|^q\le\delta|K|/2,\qquad
 |\langle w,\phi_\alpha\rangle|>\delta|K|/2.
\]
For $\Sigma_I>0$ put $F_I=\sum_{\alpha\in\mathcal A_I}a_\alpha\phi_\alpha$,
choosing $|a_\alpha|=1$ so that
$\langle w,a_\alpha\phi_\alpha\rangle=|\langle w,\phi_\alpha\rangle|$;
since $I$ meets $\GG(f)$ and $q\le2$, Cauchy--Schwarz yields
\[
 \delta^2\Sigma_I^2/4\le|\langle w,F_I\rangle|^2
 \le \lambda^{2-q}\Big(\int_I |f|^q\Big)\|F_I\|_2^2
 \le \lambda^{2-q}|I|\,\|F_I\|_2^2.
\]
To estimate the $L^2$ norm, we expand the square, noting that if a later top $(W,\xi)$ meets an earlier top $(K,\omega)$, then
$|W|\le |K|$ by construction, so $W\subset 3K$.
Since $(W,\xi)$ was not assigned to $(K,\omega)$, we must have
$|\xi-\omega||W|>\rho^{-1}$, so integrating over the
intersection of the test intervals bounds the inner product by
$1/(\pi|\xi-\omega|)\le\rho|W|$. This yields the bound
\[
 \|F_I\|_2^2\le\Sigma_I+2\rho
   \sum_{(K,\omega)\in\mathcal A_I}\Sigma_{3K}
 \le(1+6\rho\Lambda)\Sigma_I.
\]
Combining the two estimates, dividing by $\Sigma_I |I|$, and taking the
supremum, we obtain
\[ \Lambda\le N_\delta(1+6\rho\Lambda)=N_\delta+\Lambda/2\]
since $4\delta^{-2}\lambda^{2-q}=N_\delta$. Finally, sum $\Sigma_I\le 2N_\delta|I|$ over the components of $O_\delta$ to obtain \eqref{sumtops} uniformly in $\mathcal A$. To see that every pair is eventually assigned to a top,
suppose otherwise and let $(W,\xi)$ be an unassigned pair.
Since at each stage we select a remaining pair of greatest
length, every selected top $(K,\omega)$ must satisfy
$|K|\ge |W|>0$, contradicting the uniform bound
\eqref{sumtops} on the total length of the selected tops.
\end{proof}
\headpar{Passing to smaller scales.}
If $(W_b(x),\xi)$ is assigned to $(K,\omega)$, then $x\in3K$.
Set $\zeta=e(-(\xi-\omega)x)$ and
$L_\delta:=\lceil\log_2(24\pi N_\delta/\delta)\rceil
\lesssim q'\log(2/\delta)$. By \eqref{tree} and $|y-x|\le|W_j(x)|/2$
on $W_j(x)$,
\begin{equation}\label{phase}
 v_j:=\sup_{y\in W_j(x)}|e(-\xi y)-\zeta e(-\omega y)|
 \le \pi\rho^{-1}2^{j-b},\qquad
 \sum_{j\le b-L_\delta}v_j\le\delta.
\end{equation}

\parttitle{The Proof}
\begin{proof}[Proof of \eqref{dist}]
Let $\mathscr T_i$ be the family of tops from Lemma~\ref{packing}
at height $\delta_i$.
With $0<c\le1$ as in Proposition~\ref{fixed}, choose
\begin{equation}\label{u}
 u_i=c^{-1}\log\big(N_{\delta_i}\delta_i^{-p-3/2}\big)
 =\frac{\log 2}{c}\big((i+1)q'+(p+\tfrac32)i\big)
 \lesssim (p+p')(i+1),
\end{equation}
and for $(K,\omega)\in\mathscr T_i$ let $\mathcal E_{i,K,\omega}$ be
the exceptional set of Proposition~\ref{fixed} with $g=f_\omega$,
$\delta=\delta_i$ and $u=u_i$. Since $\GG(f_\omega)=\GG(f)$,
\eqref{exceptions} and \eqref{sumtops} yield
\[
 \mathscr E:=\bigcup_{i\ge1}\ \bigcup_{(K,\omega)\in\mathscr T_i}
 \mathcal E_{i,K,\omega},\qquad
 |\mathscr E|\lesssim\sum_{i\ge1}\delta_i^{-1/2}e^{-cu_i}N_{\delta_i}|O_{\delta_i}|
 =\sum_{i\ge1}\delta_i^{p+1}|O_{\delta_i}|;
\]
the set $\mathscr E$ is independent of the modulation and the truncation endpoints.

Fix $x\in\GG(f)\setminus\mathscr E$, $\xi\in\R$ and a finite interval
$[m,n]$ of indices; set $b_0=m-1$ and
\[
 b_i=\max\big(\{m-1\}\cup
 \{j\in[m,n]\cap\Z:\Cj f_\xi(x)>\delta_i\}\big)\qquad(i\ge1)
\]
so that the $b_i$ are nondecreasing, and each $j\in[m,n]$ with $\Cj f_\xi(x)>0$ belongs
to the block $b_{i-1}<j\le b_i$ for the first $i$ with $b_i\ge j$; uncovered terms vanish by \eqref{single}.

Fix a nonempty block and write $a=b_{i-1}+1$, $b=b_i$, $\delta=\delta_i$.
Then $\mathbf C_b f_\xi(x)>\delta$, while $\Cj f_\xi(x)\le2\delta$
throughout $[a,b]$ by the definition of $b_{i-1}$, using $\HL f(x)\le1$
when $i=1$.

Let $(K,\omega)$ be the top assigned to $(W_b(x),\xi)$ and put
$b_*=b-L_\delta$. By \eqref{single}, the indices $j>b_*$ in the block
contribute $O(L_\delta\delta)$; this covers the whole block if $b_*<a$, otherwise, for $a\le j\le b_*$, \eqref{phase} yields
\[
 \Cj(f_\xi-\zeta f_\omega)(x)\le v_j\HL f(x)\le v_j,\qquad
 \Cj f_\omega(x)\le 2\delta+v_j\le3\delta.
\]
Now, since $x\in3K\cap\GG(f_\omega)$ lies outside $\mathcal E_{i,K,\omega}$
and $16R_{b_*}\le |W_b(x)|\le |K|$, Proposition~\ref{fixed} applies: using the same rotation $\zeta$ throughout $[a,b_*]$, we obtain
\[
 |S_{a,b_*}f_\xi(x)|
 \le |S_{a,b_*}f_\omega(x)|+C\sum_{j=a}^{b_*}v_j
 \lesssim u_i\sqrt\delta+\delta.
\]
Restoring the last scales, we have bounded each block of $f_\xi$ (even though $\omega$ may vary with $i$), so by \eqref{u} and the
bound for $L_\delta$,
\[
 |S_{m,n}f_\xi(x)|
 \le \sum_{i:\,b_i>b_{i-1}} |S_{b_{i-1}+1,b_i}f_\xi(x)|
 \lesssim\sum_{i\ge1}\big(L_{\delta_i}\delta_i+u_i\sqrt{\delta_i}\big)
 \lesssim (p+p')\sum_{i\ge1}(i+1)2^{-i/2}.
\]
Taking the supremum over $m,n,\xi$ and using the bound for
$|\mathscr E|$ proves \eqref{dist}.
\end{proof}

\end{document}